\documentclass{amsart}%
\usepackage{amsfonts}
\usepackage{amssymb}
\usepackage{amsmath}
\usepackage{graphicx}%
\providecommand{\U}[1]{\protect\rule{.1in}{.1in}}
\theoremstyle{plain}
\newtheorem{theorem}{Theorem}[section]

\newtheorem{lemma}[theorem]{Lemma}
\newtheorem{proposition}[theorem]{Proposition}
\theoremstyle{definition}
\newtheorem{definition}[theorem]{Definition}

\theoremstyle{remark}
\newtheorem{remark}[theorem]{Remark}
\numberwithin{equation}{section}
\begin{document}
\title[Archimedean $d$-Algebra Counterexample]{Boundary-Coupling $d$-Algebras on $C([0,1]^{2})$ and Non-Extendability to the
Dedekind Completion}
\author{Mohamed Ali Toumi}
\address{Laboratoire d'Ing\'{e}nierie Math\'{e}matique LIM, \'{E}cole Polytechnique de
Tunisie, D\'{e}partement de Math\'{e}matiques, Facult\'{e} des Sciences de
Bizerte, Universit\'{e} de Carthage, Carthage, Tunisia}
\email{MohamedAli.toumi@fsb.ucar.tn}

\begin{abstract}
Unlike Archimedean $f$-algebras and almost $f$-algebras, whose multiplications
always extend to their Dedekind completions, we show that Archimedean
$d$-algebras need not admit any lattice-ordered algebra extension to their
Dedekind completions. Specifically, we endow the Banach lattice $A=C([0,1]^{2}%
)$ of real-valued continuous functions on the unit square with the
boundary-coupling $d$-algebra multiplication $(f\ast g)(x,y):=f(x,1)g(0,y).$
By decomposing the unit of $A^{\delta}$ into disjoint components supported
above and below the anti-diagonal $x+y=1$, we prove that $\ast$ admits no
positive, associative, bilinear extension to $A^{\delta}$ whatsoever.

\end{abstract}
\maketitle

\section{Introduction}

The interaction between lattice order and associative multiplication lies at
the heart of the theory of lattice-ordered algebras ($\ell$-algebras). Among
Archimedean $\ell$-algebras, three progressively broader classes play a
central role: $f$-algebras, in which multiplication preserves disjointness;
almost $f$-algebras, in which the product of any two disjoint elements
vanishes; and $d$-algebras, introduced and studied systematically by Bernau
and Huijsmans \cite{BernauHuijsmans1990}, in which left and right
multiplications by positive elements are Riesz homomorphisms.

Because every Archimedean Riesz space $A$ embeds as an order dense, majorizing
vector sublattice of its Dedekind completion $A^{\delta}$, a natural
structural question is whether a given $\ell$-algebra multiplication on $A$
can be extended to $A^{\delta}$ while preserving positivity, associativity,
and the defining lattice-algebraic identities. This extension problem was
highlighted in Huijsmans's 1991 survey \cite[Section 7, p.~166]{Huijsmans1991}%
, and its Banach lattice counterpart was later formulated by Wickstead
\cite[Question 4.1, p.~811]{Wickstead2017}. For Archimedean $f$-algebras, the
answer is classical and affirmative: the multiplication extends uniquely to an
$f$-algebra product on $A^{\delta}$. Buskes and van Rooij
\cite{BuskesVanRooij2000} established that the multiplication of every
Archimedean almost $f$-algebra likewise extends to an almost $f$-algebra
multiplication on $A^{\delta}$. In the commutative setting, Toumi
\cite[Corollary 3.3]{Toumi2013} proved that every commutative Archimedean
$d$-algebra extends to a $d$-algebra on its Dedekind completion.

For general (noncommutative) Archimedean $d$-algebras, Chil \cite[Theorem
6]{Chil2004} claimed that the multiplication of any Archimedean $d$-algebra
$A$ extends to a $d$-algebra multiplication on $A^{\delta}$. Recently, Ben
Amor \cite{BenAmor2026} disproved this claim by constructing an Archimedean
Banach lattice $d$-algebra inside the space $\ell^{\infty}(\mathbb{N}%
\times\mathbb{N})$ of bounded infinite real matrices, using a product defined
via limits along rows and columns at infinity, thereby resolving both
Huijsmans's and Wickstead's questions in the negative.

The purpose of the present paper is to provide a direct, elementary, and
self-contained topological counterexample on the classical function space
$A=C([0,1]^{2})$. Endowing $C([0,1]^{2})$ with the boundary-coupling
multiplication
\[
(f\ast g)(x,y):=f(x,1)g(0,y)\quad\text{for all }f,g\in C([0,1]^{2})\text{ and
}(x,y)\in\lbrack0,1]^{2},
\]
we obtain a Banach lattice $d$-algebra without passing to a norm completion or
sequence-space closure. Moreover, the obstruction to extending $\ast$ to
$A^{\delta}$ admits a transparent geometric explanation on the unit square
$[0,1]^{2}$: right multiplication by the strong order unit $e=1_{[0,1]^{2}}$
depends solely on values along the top edge $\{y=1\}$, whereas left
multiplication by $e$ depends solely on values along the left edge $\{x=0\}$.
Splitting $e=u+v$ in $A^{\delta}$ along the anti-diagonal $x+y=1$---which
meets the boundary at the coupling corner $(0,1)$---isolates the top edge from
the left edge so sharply that $u\star e=e$ while $e\star u=0$ for any positive
bilinear extension $\star$. Associativity then forces $e=e\star(u\star
e)=(e\star u)\star e=0,$ showing that $\ast$ admits no positive, associative,
bilinear extension to $A^{\delta}$ at all, not merely no $d$-algebra extension.

The paper is organized as follows. In Section~2, we recall the basic
definitions and verify that $(C([0,1]^{2}), *)$ is a noncommutative Banach
lattice $d$-algebra that is not an almost $f$-algebra. In Section~3, we
construct the anti-diagonal decomposition $e = u + v$ into disjoint components
in the Dedekind completion $A^{\delta}$. Finally, in Section~4, we prove
Theorem~\ref{thm:nonextend}, establishing the complete non-extendability of
$*$ to $A^{\delta}$.

\section{Preliminaries and Construction of the $d$-Algebra $(A, *)$}

Recall that a Riesz space (vector lattice) $A$ equipped with an associative
bilinear multiplication $*$ is called a \emph{lattice-ordered algebra} ($\ell
$-algebra) if $a * b \ge0$ whenever $a, b \in A^{+}$. Following
\cite{BernauHuijsmans1990}, an $\ell$-algebra $(A, *)$ is called a
\emph{$d$-algebra} if
\[
|a * b| = |a| * |b| \quad\text{for all } a, b \in A,
\]
or equivalently, if left and right multiplications by elements of $A^{+}$ are
Riesz homomorphisms:
\[
w * (a \vee b) = (w * a) \vee(w * b) \quad\text{and} \quad(a \vee b) * w = (a
* w) \vee(b * w)
\]
for all $w \in A^{+}$ and $a, b \in A$.

\begin{definition}
[{Boundary-Coupling Product on $C([0,1]^{2})$}]Let $A := C([0,1]^{2})$ be the
Banach lattice of all real-valued continuous functions on the unit square
$[0,1]^{2}$, endowed with pointwise vector space operations, pointwise lattice
operations, the supremum norm $\|f\|_{\infty} := \sup_{(x,y)\in[0,1]^{2}}
|f(x,y)|$, and the strong order unit $e := 1_{[0,1]^{2}}$. Define a binary
operation $* : A \times A \to A$ by
\[
(f * g)(x,y) := f(x,1)g(0,y)
\]
for all $f, g \in A$ and $(x,y) \in[0,1]^{2}$.
\end{definition}

\begin{proposition}
Equipped with the multiplication $*$, the space $(A, *)$ is a Banach lattice
$d$-algebra satisfying $e * e = e$ and $\|f * g\|_{\infty} \le\|f\|_{\infty}
\|g\|_{\infty}$ for all $f, g \in A$.
\end{proposition}

\begin{proof}
For any $f, g \in A$, the functions $x \mapsto f(x,1)$ and $y \mapsto g(0,y)$
are continuous on $[0,1]$, so $(x,y) \mapsto f(x,1)g(0,y)$ belongs to $A$.
Bilinearity and positivity are immediate from point evaluation, and $(e *
e)(x,y) = e(x,1)e(0,y) = 1$, so $e * e = e$. For all $f, g, h \in A$ and
$(x,y) \in[0,1]^{2}$,
\begin{align*}
((f * g) * h)(x,y)  &  = (f * g)(x,1)h(0,y) = f(x,1)g(0,1)h(0,y)\\
&  = f(x,1)(g * h)(0,y) = (f * (g * h))(x,y),
\end{align*}
so $*$ is associative. Moreover,
\[
\|f * g\|_{\infty} = \sup_{(x,y)\in[0,1]^{2}} |f(x,1)|\,|g(0,y)|
\le\|f\|_{\infty} \|g\|_{\infty},
\]
and for all $f, g \in A$ and $(x,y) \in[0,1]^{2}$,
\[
|(f * g)(x,y)| = |f(x,1)g(0,y)| = |f(x,1)|\,|g(0,y)| = (|f| * |g|)(x,y),
\]
so $|f * g| = |f| * |g|$. Thus $(A, *)$ is a Banach lattice $d$-algebra.
\end{proof}

\begin{remark}
Although $(A,\ast)$ is a $d$-algebra, it is neither commutative nor an almost
$f$-algebra (and hence not an $f$-algebra), which is essential in view of the
positive extension theorems of \cite{BuskesVanRooij2000, Toumi2013}. Indeed,
taking $f(x,y):=\max\left(  y-\frac{1}{2},0\right)  $ and $g(x,y):=\max\left(
\frac{1}{2}-y,0\right)  $ gives $f\wedge g=0$ in $A$, whereas $(f\ast
e)(x,y)=f(x,1)e(0,y)=\frac{1}{2}$ for all $(x,y)\in\lbrack0,1]^{2}$, so
$((f\ast e)\wedge g)(x,y)=\min\left(  \frac{1}{2},\max\left(  \frac{1}%
{2}-y,0\right)  \right)  \neq0$ and $(f\ast g)(x,y)=\frac{1}{2}\max\left(
\frac{1}{2}-y,0\right)  \neq0$.
\end{remark}

\section{Anti-Diagonal Decomposition in $A^{\delta}$}

Since $A = C([0,1]^{2})$ is an Archimedean Riesz space, it embeds as an order
dense, majorizing vector sublattice of its Dedekind completion $A^{\delta}$.
In particular, $e = 1_{[0,1]^{2}}$ remains a strong order unit of $A^{\delta}$
and every element $z \in A^{\delta}$ satisfies $z = \sup\{f \in A : f \le z\}$.

Define two subsets of $A^{+}$ corresponding to continuous functions bounded by
$e$ and supported strictly above or strictly below the anti-diagonal line $x +
y = 1$ (which passes through the coupling corner $(0,1)$):
\begin{align*}
\mathcal{P}  &  := \{p \in A^{+} : p \le e \text{ and } p(x,y) = 0 \text{
whenever } x + y \le1\},\\
\mathcal{Q}  &  := \{q \in A^{+} : q \le e \text{ and } q(x,y) = 0 \text{
whenever } x + y \ge1\}.
\end{align*}
Because both $\mathcal{P}$ and $\mathcal{Q}$ are non-empty and bounded above
by $e$ in $A^{\delta}$, their suprema exist in $A^{\delta}$:
\[
u := \sup\mathcal{P} \in A^{\delta}, \qquad v := \sup\mathcal{Q} \in
A^{\delta},
\]
and satisfy $0 \le u, v \le e$.

\begin{lemma}
\label{lem:decomp} In the Dedekind completion $A^{\delta}$, the elements $u$
and $v$ are disjoint complements of $e$:
\[
u \wedge v = 0 \quad\text{and} \quad u + v = e.
\]

\end{lemma}

\begin{proof}
By infinite distributivity in the Archimedean Riesz space $A^{\delta}$,
\[
u\wedge v=\left(  \sup_{p\in\mathcal{P}}p\right)  \wedge\left(  \sup
_{q\in\mathcal{Q}}q\right)  =\sup_{\substack{p\in\mathcal{P}\\q\in\mathcal{Q}%
}}(p\wedge q).
\]
For each $p\in\mathcal{P}$ and $q\in\mathcal{Q}$, the infimum $p\wedge q$
agrees with their pointwise minimum in $A$. At every $(x,y)\in\lbrack0,1]^{2}%
$, either $x+y\leq1$ (so $p(x,y)=0$) or $x+y\geq1$ (so $q(x,y)=0$). Hence
$p\wedge q=0$ for all $p\in\mathcal{P}$ and $q\in\mathcal{Q}$, which proves
$u\wedge v=0$. Consequently,
\[
u+v=(u\wedge v)+(u\vee v)=u\vee v\leq e.
\]

Suppose toward a contradiction that $e - (u + v) > 0$ in $A^{\delta}$. Since
$A$ is order dense in $A^{\delta}$, there exists $f \in A$ such that $0 < f
\le e - (u + v)$ in $A^{\delta}$. Because $f \in C([0,1]^{2})^{+}$ is
continuous and not identically zero, the open set $\{(x,y) \in[0,1]^{2} :
f(x,y) > 0\}$ is non-empty. Since the segment $\{(x,y) \in[0,1]^{2} : x + y =
1\}$ has empty interior in $[0,1]^{2}$, we can choose a point $(x_{0}, y_{0})
\in(0,1)^{2}$ with $x_{0} + y_{0} \ne1$ and $f(x_{0}, y_{0}) > 0$.

Set $\eta:= \frac{1}{2} f(x_{0}, y_{0}) > 0$. By continuity of $f$, there
exists an open neighborhood $W \subset(0,1)^{2} \setminus\{(x,y) \in[0,1]^{2}
: x + y = 1\}$ of $(x_{0}, y_{0})$ such that $f(x,y) \ge\eta$ for all $(x,y)
\in W$. Choose a continuous bump function $g \in A^{+}$ supported in $W$ such
that $0 \le g \le\eta e$ and $g(x_{0}, y_{0}) = \eta$. Then:

\begin{enumerate}
\item $0 \le g \le f \le e - (u + v)$ in $A^{\delta}$.

\item $0 \le\frac{1}{\eta}g \le e$ in $A$, and $\frac{1}{\eta}g$ vanishes
identically on $\{x + y \le1\}$ if $x_{0} + y_{0} > 1$ (so $\frac{1}{\eta}g
\in\mathcal{P}$ and hence $\frac{1}{\eta}g \le u \le u + v$), or vanishes
identically on $\{x + y \ge1\}$ if $x_{0} + y_{0} < 1$ (so $\frac{1}{\eta}g
\in\mathcal{Q}$ and hence $\frac{1}{\eta}g \le v \le u + v$).
\end{enumerate}

Adding the two inequalities $g\leq e-(u+v)$ and $\frac{1}{\eta}g\leq u+v$ in
$A^{\delta}$ yields
\[
0\leq\left(  1+\frac{1}{\eta}\right)  g\leq e\quad\text{in }A^{\delta}\text{
(and hence in }A\text{)}.
\]
Evaluating at $(x_{0},y_{0})$ gives $\left(  1+\frac{1}{\eta}\right)
\eta=1+\eta\leq1$, contradicting $\eta>0$. Thus $u+v=e$.
\end{proof}

\section{Non-Extendability of the Multiplication to $A^{\delta}$}

\begin{theorem}
\label{thm:nonextend} There does not exist any positive, associative, bilinear
multiplication $\star: A^{\delta} \times A^{\delta} \to A^{\delta}$ extending
$*$ (i.e., satisfying $f \star g = f * g$ for all $f, g \in A$ and $z_{1}
\star z_{2} \ge0$ for all $z_{1}, z_{2} \in(A^{\delta})^{+}$). In particular,
$(A, *)$ cannot be extended to a $d$-algebra (or even an $\ell$-algebra) on
its Dedekind completion $A^{\delta}$.
\end{theorem}

\begin{proof}
Suppose toward a contradiction that $\star: A^{\delta} \times A^{\delta} \to
A^{\delta}$ is a positive, associative, bilinear map extending $*$. For any
real numbers $0 < \alpha< \beta< 1$, let $\chi_{\alpha,\beta} \in
C([0,1])^{+}$ denote the continuous piecewise linear cutoff function
\[
\chi_{\alpha,\beta}(t) :=
\begin{cases}
0 & \text{if } 0 \le t \le\dfrac{\alpha}{2} \text{ or } \dfrac{\beta+ 1}{2}
\le t \le1,\\[2ex]%
\dfrac{2t - \alpha}{\alpha} & \text{if } \dfrac{\alpha}{2} < t <
\alpha,\\[2ex]%
1 & \text{if } \alpha\le t \le\beta,\\[2ex]%
\dfrac{\beta+ 1 - 2t}{1 - \beta} & \text{if } \beta< t < \dfrac{\beta+ 1}{2},
\end{cases}
\]
which satisfies $0 \le\chi_{\alpha,\beta}(t) \le1$ on $[0,1]$ and
$\chi_{\alpha,\beta}(t) = 1$ for all $t \in[\alpha, \beta]$.

\medskip\noindent\textbf{Step 1: Proof that $u\star e=e$.} Fix arbitrary
$0<a<b<1$ and define $P_{a,b}\in A^{+}$ by
\[
P_{a,b}(x,y):=\max\left(  0,\min\left(  1,\frac{x+y-1}{a}\right)  \right)
\chi_{a,b}(x)\quad\text{for all }(x,y)\in\lbrack0,1]^{2}.
\]
Clearly $P_{a,b}\in A^{+}$ with $0\leq P_{a,b}\leq e$, and whenever $x+y\leq1$
we have $\frac{x+y-1}{a}\leq0$, so $P_{a,b}(x,y)=0$. Hence $P_{a,b}%
\in\mathcal{P}$, which gives $P_{a,b}\leq u$ in $A^{\delta}$.

On the top edge $y = 1$, for every $x \in[a,b]$ we have $\frac{x + 1 - 1}{a} =
\frac{x}{a} \ge1$ and $\chi_{a,b}(x) = 1$, so $P_{a,b}(x,1) = 1$. In $A$,
$(P_{a,b} * e)(x,y) = P_{a,b}(x,1)e(0,y) = P_{a,b}(x,1)$ for all $(x,y)
\in[0,1]^{2}$. By positivity of $\star$ and $0 \le P_{a,b} \le u \le e$,
\[
P_{a,b} * e = P_{a,b} \star e \le u \star e \le e \star e = e * e = e
\quad\text{in } A^{\delta},
\]
and therefore $0 \le e - (u \star e) \le e - (P_{a,b} * e)$ in $A^{\delta}$.

If $e - (u \star e) > 0$, order denseness of $A$ in $A^{\delta}$ yields $f \in
A$ such that $0 < f \le e - (u \star e)$. Hence $0 < f \le e - (P_{a,b} * e)$
in $A$ for every $0 < a < b < 1$. Evaluating at any $(x,y) \in[a,b]
\times[0,1]$ gives
\[
0 \le f(x,y) \le1 - P_{a,b}(x,1) = 0,
\]
so $f$ vanishes on $(0,1) \times[0,1]$. By continuity on $[0,1]^{2}$, $f = 0$,
a contradiction. Thus
\[
u \star e = e.
\]

\medskip\noindent\textbf{Step 2: Proof that $e\star v=e$.} Symmetrically, fix
arbitrary $0<c<d<1$ and define $Q_{c,d}\in A^{+}$ by
\[
Q_{c,d}(x,y):=\max\left(  0,\min\left(  1,\frac{1-x-y}{1-d}\right)  \right)
\chi_{c,d}(y)\quad\text{for all }(x,y)\in\lbrack0,1]^{2}.
\]
Then $Q_{c,d}\in A^{+}$ with $0\leq Q_{c,d}\leq e$, and whenever $x+y\geq1$ we
have $\frac{1-x-y}{1-d}\leq0$, so $Q_{c,d}(x,y)=0$. Hence $Q_{c,d}%
\in\mathcal{Q}$, which gives $Q_{c,d}\leq v$ in $A^{\delta}$.

On the left edge $x = 0$, for every $y \in[c,d]$ we have $\frac{1 - 0 - y}{1 -
d} = \frac{1 - y}{1 - d} \ge1$ and $\chi_{c,d}(y) = 1$, so $Q_{c,d}(0,y) = 1$.
In $A$, $(e * Q_{c,d})(x,y) = e(x,1)Q_{c,d}(0,y) = Q_{c,d}(0,y)$ for all
$(x,y) \in[0,1]^{2}$. By positivity of $\star$ and $0 \le Q_{c,d} \le v \le
e$,
\[
e * Q_{c,d} = e \star Q_{c,d} \le e \star v \le e \star e = e * e = e
\quad\text{in } A^{\delta},
\]
and therefore $0 \le e - (e \star v) \le e - (e * Q_{c,d})$ in $A^{\delta}$.

If $e - (e \star v) > 0$, order denseness of $A$ in $A^{\delta}$ yields $f \in
A$ such that $0 < f \le e - (e \star v)$. Hence $0 < f \le e - (e * Q_{c,d})$
in $A$ for every $0 < c < d < 1$. Evaluating at any $(x,y) \in[0,1]
\times[c,d]$ gives
\[
0 \le f(x,y) \le1 - Q_{c,d}(0,y) = 0,
\]
so $f$ vanishes on $[0,1] \times(0,1)$. By continuity on $[0,1]^{2}$, $f = 0$,
a contradiction. Thus
\[
e \star v = e.
\]

\medskip\noindent\textbf{Step 3: Proof that $e \star u = 0$.} Applying
Lemma~\ref{lem:decomp} ($u + v = e$), bilinearity of $\star$, and Step~2
gives
\[
e = e * e = e \star e = e \star(u + v) = e \star u + e \star v = e \star u +
e,
\]
which forces $e \star u = 0$ in $A^{\delta}$.

\medskip\noindent\textbf{Step 4: Associativity contradiction.} By
associativity of $\star$ together with Steps~1 and~3,
\[
e = e * e = e \star e = e \star(u \star e) = (e \star u) \star e = 0 \star e =
0,
\]
contradicting $e \ne0$.
\end{proof}

\end{document}